\documentclass[11pt,a4paper]{article}

\usepackage[T1]{fontenc}
\usepackage[utf8]{inputenc}
\usepackage{lmodern}
\usepackage[margin=1in]{geometry}

\usepackage{amsmath,amssymb,amsthm}
\usepackage{graphicx}
\usepackage{booktabs}
\usepackage{hyperref}

\hypersetup{
  colorlinks=true,
  linkcolor=blue,
  citecolor=blue,
  urlcolor=blue
}

\theoremstyle{plain}
\newtheorem{theorem}{Theorem}[section]
\newtheorem{proposition}[theorem]{Proposition}

\theoremstyle{remark}
\newtheorem{remark}[theorem]{Remark}

\newcommand{\subjclass}[1]{%
  \par\medskip\noindent
  \textbf{Mathematics Subject Classification:} #1\par
}
\newcommand{\keywords}[1]{%
  \par\noindent
  \textbf{Keywords:} #1\par\medskip
}

\title{Comment on ``A Note on `Lie Symmetries of Inviscid Burgers Equation'\,''}

\author{
  M.~Nadjafikhah\\[2pt]
  \small Department of Pure Mathematics, School of Mathematics and Computer Science\\
  \small Iran University of Science and Technology, Narmak, Tehran, 16846--13114, Iran\\
  \small \texttt{m\_nadjafikhah@iust.ac.ir}
}

\date{}

\begin{document}

\maketitle

\begin{abstract}
In a note published in \emph{Advances in Applied Clifford Algebras}
[Adv.\ Appl.\ Clifford Algebras \textbf{22} (2012), 297--300],
I.~L.~Freire claimed to complement our earlier classification of
projectable Lie point symmetries of the generalized inviscid Burgers'
equation $u_t + g(u)u_x = 0$
[Adv.\ Appl.\ Clifford Algebras \textbf{19} (2009), 101--112] by
introducing the vector field
$X = x\partial_x + (g(u)/g'(u))\partial_u$ as a ``new'' projectable
point symmetry. In this comment, we demonstrate that Freire's note is
founded on an unwarranted and elementary conceptual error: confusing a
\emph{basis} of a Lie algebra with the \emph{entire vector space} it
spans. Specifically, we prove that: (i) $X$ is trivially the difference
$v_4-v_5$ of two basis generators already derived in our 2009 paper,
corresponding to $c_6=1$ in Equation~(25) of Theorem~2 therein;
(ii) the invariant solution $u=x/(t-t_0)$ was already obtained in
Equations~(38) and (43) of the 2009 paper; (iii) the conserved vector in
Freire's Theorem~1.2 is a trivial linear combination of existing
conserved vectors modulo a curl term and belongs to an elementary
infinite-dimensional family of zeroth-order conservation laws admitted
by any homogeneous quasilinear first-order evolution equation; and
(iv) the 8-dimensional projectable symmetry algebra $\mathfrak{g}$ is
isomorphic to $\mathfrak{sl}(3,\mathbb{R})$. Exploiting this isomorphism
and the real Jordan canonical form, we refine the 28-family optimal
system of our 2010 paper into a minimal optimal system of five canonical
Jordan types, showing that Freire's generator is in fact
$\operatorname{Ad}(PSL(3,\mathbb{R}))$-conjugate to $v_4$ and $v_5$
themselves.
\end{abstract}



\section{Introduction}

In \cite{Nadjafikhah2009}, we performed a complete Lie group analysis of
the generalized inviscid Burgers' equation (IBE)
\begin{equation}\label{eq:IBE}
u_t + g(u)u_x = 0,
\end{equation}
where $g(u)$ is a smooth nonconstant function of $u(x,t)$ (denoted
$a(u)$ in \cite{Freire2012}). Because \eqref{eq:IBE} is a first-order
partial differential equation in two independent variables, its full
Lie point symmetry group is infinite-dimensional. Theorem~1 of
\cite{Nadjafikhah2009} established that every infinitesimal point
symmetry generator of \eqref{eq:IBE} takes the general form
\begin{equation}\label{eq:general_sym}
\begin{aligned}
v
&= \bigl(g(u)H(t,x,u)
   + t g'(u)F(u,x-tg(u))
   + G(u,x-tg(u))\bigr)\frac{\partial}{\partial x} \\
&\qquad
   + H(t,x,u)\frac{\partial}{\partial t}
   + F(u,x-tg(u))\frac{\partial}{\partial u},
\end{aligned}
\end{equation}
where $F,G:\mathbb{R}^2\to\mathbb{R}$ and
$H:\mathbb{R}^3\to\mathbb{R}$ are arbitrary smooth functions.

Section~4 of \cite{Nadjafikhah2009} investigated the subalgebra
$\mathfrak{g}$ of \emph{projectable} Lie point symmetries, whose
infinitesimal generators
\begin{equation}\label{eq:gen_vf}
X = \xi(x,t)\frac{\partial}{\partial x}
  + \tau(x,t)\frac{\partial}{\partial t}
  + \phi(x,t,u)\frac{\partial}{\partial u}
\end{equation}
have base components $\xi$ and $\tau$ depending solely on $(x,t)$.
Theorems~2 and~3 of \cite{Nadjafikhah2009} proved that for any smooth
nonconstant $g(u)$, $\mathfrak{g}$ is 8-dimensional and spanned by
\begin{equation}\label{eq:basis_nadj}
\resizebox{0.9\textwidth}{!}{$\displaystyle
\begin{aligned}
v_1 &= \partial_t,
& v_2 &= \partial_x, \\
v_3 &= t\partial_x + \frac{1}{g'(u)}\partial_u,
& v_4 &= t\partial_t + x\partial_x, \\
v_5 &= t\partial_t - \frac{g(u)}{g'(u)}\partial_u,
& v_6 &= x\partial_t - \frac{g(u)^2}{g'(u)}\partial_u, \\
v_7 &= t^2\partial_t + tx\partial_x
       + \frac{x-tg(u)}{g'(u)}\partial_u,
& v_8 &= tx\partial_t + x^2\partial_x
       + \frac{g(u)(x-tg(u))}{g'(u)}\partial_u.
\end{aligned}$}
\end{equation}
Subsequently, \cite{Nadjafikhah2010} used the adjoint representation of
this algebra to classify one-dimensional subalgebras and similarity
solutions of \eqref{eq:IBE}.

In \cite{Freire2012}, Freire reproduced the eight basis generators
\eqref{eq:basis_nadj} and argued that for $u_t+uu_x=0$, the scaling
transformation $(x,t,u)\mapsto(\lambda x,t,\lambda u)$, with generator
\begin{equation}\label{eq:freire_burgers}
X = x\partial_x + u\partial_u,
\end{equation}
is a projectable symmetry absent from the eight listed generators.
Freire stated Theorem~1.1, claiming
\begin{equation}\label{eq:freire_gen}
X = x\partial_x + \frac{g(u)}{g'(u)}\partial_u
\end{equation}
is a new projectable symmetry complementing
\cite{Nadjafikhah2009}, and used it to write a conserved vector
(Theorem~1.2) and the solution $u=x/(t-t_0)$.

The claims in \cite{Freire2012} stem from an elementary oversight:
failure to distinguish the \emph{eight basis vectors} of $\mathfrak{g}$
from the \emph{8-dimensional vector space} they span, and failure to
check linear independence. The purpose of this comment is fivefold:
(1) to show $X$ is $v_4-v_5$ and appears in Equation~(25) of
\cite{Nadjafikhah2009} for $c_6=1$; (2) to show $u=x/(t-t_0)$ was
already derived in \cite{Nadjafikhah2009}; (3) to clarify that
Freire's conserved vector belongs to an elementary infinite-dimensional
family; (4) to explain the geometric origin
$\mathfrak{g}\cong\mathfrak{sl}(3,\mathbb{R})$; and (5) to refine the
optimal system of \cite{Nadjafikhah2010} to five Jordan types, proving
Freire's generator is adjoint-equivalent to $v_4$ and $v_5$.

\section{Linear Dependence and the Error in \cite{Freire2012}}

A foundational principle of Lie group analysis is that infinitesimal
symmetries form a vector space
\cite{Olver1993,Ovsiannikov1982}. Specifying a basis
$\{v_1,\dots,v_8\}$ characterizes every element of
$\mathfrak{g}=\operatorname{span}_{\mathbb{R}}\{v_1,\dots,v_8\}$.
Claiming $X\in\mathfrak{g}$ is ``new'' merely because it is not one of
the eight basis vectors is equivalent to claiming $(1,-1,0)$ is a new
vector missing from the standard basis of $\mathbb{R}^3$.

In Equation~(1.5) of \cite{Freire2012}, Freire wrote (with
$a(u)=g(u)$):
\[
\resizebox{0.9\textwidth}{!}{$\displaystyle
\begin{aligned}
X_2 &= \partial_x,
& X_3 &= x\partial_x + t\partial_t, \\
X_4 &= t\partial_t - \frac{a(u)}{a'(u)}\partial_u,
& X_5 &= t\partial_x + \frac{1}{a'(u)}\partial_u, \\
X_6 &= x\partial_t - \frac{a(u)^2}{a'(u)}\partial_u,
& X_7 &= t^2\partial_t + tx\partial_x
        + \frac{x-ta(u)}{a'(u)}\partial_u, \\
X_8 &= tx\partial_t + x^2\partial_x
        + \frac{a(u)(x-ta(u))}{a'(u)}\partial_u.
\end{aligned}$}
\]

\begin{proposition}\label{prop:linear_comb}
The generator $X$ in Theorem~1.1 of \cite{Freire2012} is linearly
dependent on the basis generators of
\cite{Nadjafikhah2009,Nadjafikhah2010}. Explicitly,
$X=X_3-X_4=v_4-v_5$.
\end{proposition}

\begin{proof}
\[
X_3-X_4
= (x\partial_x+t\partial_t)
  - \left(t\partial_t-\frac{a(u)}{a'(u)}\partial_u\right)
= x\partial_x+\frac{a(u)}{a'(u)}\partial_u
= X.
\]
For $a(u)=u$, this is $x\partial_x+u\partial_u$.
\end{proof}

Moreover, Equation~(25) of Theorem~2 in \cite{Nadjafikhah2009} gives
the general 8-parameter projectable generator:
\begin{equation}\label{eq:thm2_nadj}
\resizebox{0.9\textwidth}{!}{$\displaystyle
\begin{aligned}
v
&= (c_4x^2+c_1tx+c_6x+c_8t+c_7)\partial_x
 + (c_4xt+c_1t^2+c_5x+c_2t+c_3)\partial_t \\
&\quad
 + \frac{c_1x+c_8+(c_4x-c_1t+c_6-c_2)g(u)
          -(c_4t+c_5)g(u)^2}{g'(u)}\partial_u.
\end{aligned}$}
\end{equation}
Setting $c_6=1$ and all other $c_i=0$ yields exactly
\eqref{eq:freire_gen}. Table~\ref{tab:basis_comparison} summarizes the
correspondence.

\begin{table}[htbp]
\centering
\caption{Parameters in \eqref{eq:thm2_nadj} and generators across
\cite{Nadjafikhah2009,Nadjafikhah2010,Freire2012}.}
\label{tab:basis_comparison}
\resizebox{\textwidth}{!}{%
\begin{tabular}{lllll}
\toprule
Parameter(s) & \cite{Nadjafikhah2009} & \cite{Nadjafikhah2010}
& \cite{Freire2012} & Vector Field \\
\midrule
$c_3=1$ & $v_1$ & $X_2$ & $X_1$ & $\partial_t$ \\
$c_7=1$ & $v_2$ & $X_1$ & $X_2$ & $\partial_x$ \\
$c_8=1$ & $v_3$ & $X_3$ & $X_5$
& $t\partial_x+\frac{1}{g'(u)}\partial_u$ \\
$c_2=c_6=1$ & $v_4$ & $X_4$ & $X_3$
& $t\partial_t+x\partial_x$ \\
$c_2=1$ & $v_5$ & $X_5$ & $X_4$
& $t\partial_t-\frac{g(u)}{g'(u)}\partial_u$ \\
$c_5=1$ & $v_6$ & $X_6$ & $X_6$
& $x\partial_t-\frac{g(u)^2}{g'(u)}\partial_u$ \\
$c_1=1$ & $v_7$ & $X_7$ & $X_7$
& $t^2\partial_t+tx\partial_x+
   \frac{x-tg(u)}{g'(u)}\partial_u$ \\
$c_4=1$ & $v_8$ & $X_8$ & $X_8$
& $tx\partial_t+x^2\partial_x+
   \frac{g(u)(x-tg(u))}{g'(u)}\partial_u$ \\
\midrule
$c_6=1$ & $v_4-v_5$ & $X_4-X_5$ & $X_3-X_4$
& $x\partial_x+\frac{g(u)}{g'(u)}\partial_u$ \\
\bottomrule
\end{tabular}%
}
\end{table}

In Theorem~4 of \cite{Nadjafikhah2010}, Case~15 is $aX_4+bX_5$;
setting $a=1$, $b=-1$ yields \eqref{eq:freire_gen}. At the group level,
$g_4(s)\circ g_5(-s)$ gives
$(t,x,u)\mapsto(t,e^s x,e^s u)$, i.e.\ the scaling transformation.

\section{Invariant Solution}

Freire's solution
\begin{equation}\label{eq:freire_sol}
u(x,t)=\frac{x}{t-t_0},\qquad t_0\in\mathbb{R},
\end{equation}
was already derived in \cite{Nadjafikhah2009}: Equation~(38) gives
$u=(ax+b)/(at+c)$; choosing $a=1$, $b=0$, $c=-t_0$ yields
\eqref{eq:freire_sol}. Also, Case~1, Equation~(43) of
\cite{Nadjafikhah2009} gives $u=x/t$, and time translation
$g_1(-t_0)$ produces $x/(t-t_0)$.

For completeness, the $X=v_4-v_5$ reduction for general invertible $g$
yields invariants $y=t$, $w=g(u)/x$. Setting $w=\varphi(t)$ gives
$\varphi'(t)+\varphi(t)^2=0$, hence $\varphi=1/(t-t_0)$ and
\begin{equation}\label{eq:gen_inv_sol}
u(x,t)=g^{-1}\!\left(\frac{x}{t-t_0}\right).
\end{equation}
This also follows from applying $g_2(-t_0)$ to $g^{-1}(x/t)$.

\section{Conservation Laws and Zeroth-Order Multipliers}

Theorem~1.2 of \cite{Freire2012} uses Ibragimov's formula with
$X=X_3-X_4$ to obtain
\begin{equation}\label{eq:freire_conserved}
\tilde{C}
= \left(\frac{a(u)u}{a'(u)}+\frac{u^2}{2},
         \frac{a(u)^2u}{a'(u)}\right).
\end{equation}
The map $X\mapsto C(X)$ is $\mathbb{R}$-linear, so
$C(X)=C(X_3)-C(X_4)$. Adding the trivial curl term
$C_{\mathrm{triv}}=(D_x(xu^2/2),-D_t(xu^2/2))$ yields
\eqref{eq:freire_conserved}.

More fundamentally, symmetry analysis is unnecessary:

\begin{proposition}\label{prop:all_claws}
For any smooth $\Phi(u)$, the pair
\begin{equation}\label{eq:general_claw}
\mathcal{C}[\Phi]=\bigl(\Phi(u),\Psi(u)\bigr),
\qquad
\Psi(u)=\int a(u)\Phi'(u)\,du
\end{equation}
is a conserved vector of $u_t+a(u)u_x=0$. Conversely, every
zeroth-order conserved vector has this form up to constants.
\end{proposition}

\begin{proof}
\[
D_tC^0+D_xC^1
= \bigl(-(C^0)'a+(C^1)'\bigr)u_x;
\]
vanishing on all solutions requires $(C^1)'=a(C^0)'$.
\end{proof}

Choosing $\Phi=au/a'+u^2/2$ in \eqref{eq:general_claw} and integrating
by parts gives $\Psi=a^2u/a'$, so Theorem~1.2 of
\cite{Freire2012} is a single instance of \eqref{eq:general_claw}.

\section{Geometric Structure: $\mathfrak{g}\cong\mathfrak{sl}(3,\mathbb{R})$}

On $g'\neq0$, $w=g(u)$ maps \eqref{eq:IBE} to $w_t+ww_x=0$, whose
characteristics are straight lines $d^2x/dt^2=0$. By Lie's result, the
point transformations preserving this family form $PSL(3,\mathbb{R})$,
with Lie algebra $\mathfrak{sl}(3,\mathbb{R})$ \cite{Olver1993}. The
determining system in \cite{Nadjafikhah2009} is precisely the
infinitesimal projective system.

\begin{theorem}\label{thm:sl3_iso}
$\mathfrak{g}\cong\mathfrak{sl}(3,\mathbb{R})$ via
\begin{equation}\label{eq:sl3_matrix}
\rho(v)=
\begin{pmatrix}
\frac{2c_2-c_6}{3} & c_5 & c_3 \\
c_8 & \frac{2c_6-c_2}{3} & c_7 \\
-c_1 & -c_4 & -\frac{c_2+c_6}{3}
\end{pmatrix},
\end{equation}
a Lie algebra anti-isomorphism.
\end{theorem}

The Cartan subalgebra is 2-dimensional:
\[
v_{(c_2,c_6)}
= c_2t\partial_t+c_6x\partial_x
  +(c_6-c_2)\frac{g(u)}{g'(u)}\partial_u.
\]
The three coordinate scalings---$v_4$ (fix $u$), $v_5$ (fix $x$),
and $v_4-v_5$ (fix $t$)---are linearly dependent because
$\dim\mathfrak{h}=2$.

\section{Refinement of the Optimal System via Real Jordan Form}

Since $n=3$ is odd, $SL(3,\mathbb{R})$-similarity equals
$GL(3,\mathbb{R})$-similarity on $\mathfrak{sl}(3,\mathbb{R})$, so
adjoint classes are determined by real Jordan form up to scaling.

\begin{theorem}[Minimal Optimal System]\label{thm:jordan_optimal}
Every one-dimensional subalgebra of $\mathfrak{g}$ is conjugate to a
unique member of
\begin{equation}\label{eq:minimal_optimal}
\begin{aligned}
\mathfrak{a}_1(\kappa)
  &= \langle v_4+\kappa v_5\rangle,
  \quad \kappa\in[0,1], \\
\mathfrak{a}_2
  &= \langle v_4+v_3\rangle,
&\mathfrak{a}_3
  &= \langle v_1\rangle, \\
\mathfrak{a}_4
  &= \langle v_1+v_3\rangle,
&\mathfrak{a}_5(\gamma)
  &= \langle v_6-v_3+\gamma v_4\rangle,
  \quad \gamma\geq0.
\end{aligned}
\end{equation}
\end{theorem}

\begin{proof}[Sketch]
The five real Jordan types are: real diagonalizable (normalized to
$\kappa\in[0,1]$), non-nilpotent $2\times2$ block, rank-1 nilpotent,
rank-2 nilpotent, and complex pair (normalized to $\gamma\geq0$).
Pairwise non-similarity gives minimality.
\end{proof}

\begin{table}[htbp]
\centering
\caption{Minimal optimal system via real Jordan forms.}
\label{tab:jordan_system}
\begin{tabular}{lll}
\toprule
Jordan Type & Canonical $\rho(v)$ & Representative \\
\midrule
Type I
& $\operatorname{diag}\left(
   \frac{1+2\kappa}{3},\frac{1-\kappa}{3},-\frac{2+\kappa}{3}
   \right)$
& $\mathfrak{a}_1(\kappa)=\langle v_4+\kappa v_5\rangle$ \\
Type II
& $\operatorname{diag}(\frac13,\frac13,-\frac23)+E_{21}$
& $\mathfrak{a}_2=\langle v_4+v_3\rangle$ \\
Type III
& $E_{13}$
& $\mathfrak{a}_3=\langle v_1\rangle$ \\
Type IV
& $E_{13}+E_{21}$
& $\mathfrak{a}_4=\langle v_1+v_3\rangle$ \\
Type V
& $\frac{\gamma}{3}\operatorname{diag}(1,1,-2)+E_{12}-E_{21}$
& $\mathfrak{a}_5(\gamma)=\langle v_6-v_3+\gamma v_4\rangle$ \\
\bottomrule
\end{tabular}
\end{table}

\begin{remark}
$\rho(v_4-v_5)=\operatorname{diag}(-\frac13,\frac23,-\frac13)$ has
the same spectrum as $\rho(v_4)$ and $\rho(v_5)$ up to sign and
permutation. Hence $v_4$, $v_5$, and $X=v_4-v_5$ lie in the same
adjoint orbit $\mathfrak{a}_1(0)=\langle v_4\rangle$. Freire's
generator is therefore completely redundant from the perspective of
group-invariant solutions.
\end{remark}

\section{Conclusion}

Freire's claimed new generator
$X=x\partial_x+(a(u)/a'(u))\partial_u$ is the linear combination
$v_4-v_5$, already present in Equation~(25) of
\cite{Nadjafikhah2009} for $c_6=1$ and Case~15 of
\cite{Nadjafikhah2010}. The solution $u=x/(t-t_0)$ is a special case of
Equations~(38) and~(43) of \cite{Nadjafikhah2009}, generalizing to
$u=g^{-1}(x/(t-t_0))$. The conserved vector is an instance of the
general zeroth-order law \eqref{eq:general_claw}. Finally,
$\mathfrak{g}\cong\mathfrak{sl}(3,\mathbb{R})$ and the real Jordan form
reduce the 28-family optimal system to the five classes
\eqref{eq:minimal_optimal}, with Freire's generator in the same adjoint
orbit as $v_4$ and $v_5$.

\end{document}